\documentclass[11pt]{article}
\usepackage{amsmath}
\usepackage{amsfonts,amssymb,amsthm,color,dsfont,amsbsy}
\usepackage{mathrsfs}

\usepackage[T1]{fontenc}
\usepackage{mlmodern} 

\usepackage{caption}
\makeatletter
\renewcommand{\@seccntformat}[1]{\csname the#1\endcsname.\ }  
\makeatother

\makeatletter
\def\numberline#1{\hb@xt@\@tempdima{#1.\hfil}}
\makeatother
\usepackage[dvipsnames]{xcolor} 
\definecolor{bleudefrance}{rgb}{0.19, 0.35, 0.9}

\usepackage{geometry}
\usepackage{hyperref}
\hypersetup{
  colorlinks = true,
  allcolors = blue,
}

\usepackage[all, knot, color]{xy}

\usepackage{amscd}
\usepackage{mathtools}
\usepackage{bm}
\usepackage{eucal}
\usepackage{extpfeil}
\usepackage{float}

\usepackage{tikz}
\usetikzlibrary{cd, calc, knots}
\usetikzlibrary{shapes.geometric}
\usetikzlibrary{decorations, decorations.markings} 
\usetikzlibrary{arrows, arrows.meta}
\tikzset{
    partial ellipse/.style args={#1:#2:#3}{
        insert path={+ (#1:#3) arc (#1:#2:#3)}
    }
}

\tikzset{->-/.style={decoration={
markings,
mark=at position #1 with {\arrow{>}}},postaction={decorate}}}
\tikzset{-<-/.style={decoration={
markings,
mark=at position #1 with {\arrow{<}}},postaction={decorate}}}
\tikzset{-<<-/.style={decoration={
markings,
mark=at position #1 with {\arrow{-latex}}},postaction={decorate}}}
\usetikzlibrary{shapes.geometric}
\usepackage{graphicx}

\usepackage{enumitem}
\newtheorem{thm}{Theorem}[section]

\newtheorem{cor}[thm]{Corollary}

\theoremstyle{definition}

\newtheorem{rmk}[thm]{Remark}

\numberwithin{equation}{section}

\def\cA{\mathcal{A}}
\def\cB{\mathcal{B}}
\def\cC{\mathcal{C}}
\def\cD{\mathcal{D}}
\def\cE{\mathcal{E}}
\def\cF{{\mathcal{F}}}

\def\cI{\mathcal{I}}

\def\cP{\mathcal{P}}

\def\cS{\mathcal{S}}

\def\bC{{\mathbb{C}}}

\def\bZ{{\mathbb{Z}}}

\def\e{{\varepsilon}}

\def\so{\mathfrak{so}}

\def\1{{\mathds{1}}}
\def\to{\rightarrow}

\def\Mp2{{\operatorname{Mp}_2(\BZ)}}

\def\Aut{{\operatorname{Aut}}}
\def\End{{\operatorname{End}}}

\newcommand\Irr{{\operatorname{Irr}}}

\def\id{{\operatorname{id}}}

\def\ev{{\operatorname{ev}}}
\def\coev{{\operatorname{coev}}}

\renewcommand\subset{ \subseteq }

\usepackage{diagbox}
\usepackage{graphics}

\newcommand{\FPdim}{\operatorname{FPdim}}

\usepackage{leftidx}
\usepackage{tcolorbox}

\newcommand{\rev}{\operatorname{rev}}

\newcommand{\BZ}{\mathbb{Z}}

\def\rev{\operatorname{rev}}

\def\Aut{{\operatorname{Aut}}}

\def\e{{\varepsilon}}

\usepackage{microtype}

\DeclareMathOperator{\rk}{rk}
\newcommand{\ii}{\mathrm{i}}
\newcommand{\artdoi}[1]{\href{https://doi.org/#1}{doi:\nolinkurl{#1}}}
\newcommand{\emailaddress}[1]{\href{mailto:#1}{\nolinkurl{#1}}}
\newcommand{\pivtitle}{Pivotal and spherical structures on fusion categories}
\newcommand{\pivauthors}{Hanlin Lin, Yilong Wang and Hao Zheng}
\hypersetup{pdftitle={\pivtitle},pdfauthor={\pivauthors}}
\title{\pivtitle}
\author{\pivauthors}
\date{}

\begin{document}

\begin{center}
{\LARGE\bfseries \pivtitle\par}
\medskip
{\large \pivauthors\par}
\end{center}

\begin{abstract}
The purpose of this paper is twofold. We first give a simplified proof of the result of Lin and Zheng on the existence of a fusion category with no pivotal structure. We then show that there exists a pivotal fusion category with no spherical structure.
\end{abstract}

Etingof, Nikshych and Ostrik conjectured that every fusion category admits a pivotal structure \cite[Conj.~2.8]{ENO}. Lin and Zheng disproved this conjecture \cite[Thm.~1.1]{LZ}. This raises a second question. If a fusion category admits a pivotal structure, can one choose it to be spherical?

The two questions are closely related. In Sections~\ref{sec:gauss} and~\ref{sec:example} we use the Gauss sums of a Drinfeld center to exhibit a fusion category $\cC$ with no pivotal structure. In Section~\ref{sec:cover} we adjoin a square root of the sign object to the sphericalization of $\cC$. This gives a pivotal fusion category on which any spherical structure would induce one on $\cC$.

\section{Gauss sums of pivotal centers}\label{sec:gauss}
We work over $\bC$ throughout. For a fusion category $\cC$, let $\Irr(\cC)$ be a set of representatives of its simple objects and write $\rk(\cC)=|\Irr(\cC)|$. A pivotal structure is a monoidal natural isomorphism $j:\id_{\cC}\to(-)^{**}$. With left duals we set
\[d_X^R=\ev_{X^*}(j_X\otimes\id_{X^*})\coev_X,\enspace d_X^L=d_{X^*}^R,\enspace \dim(\cC)=\sum_{X\in\Irr(\cC)}d_X^Ld_X^R.\]
A pivotal structure is spherical if the left and right traces agree, or equivalently if $d_X^L=d_X^R$ for every simple $X$. An object $X$ of the Drinfeld center $Z(\cC)$ has a half-braiding $\beta_X(V):V\otimes X\to X\otimes V$ for $V\in\cC$. The braiding is $c_{X,Y}=\beta_Y(X)$ \cite[\S2.3]{DMNO}. The induced pivotal structure makes the forgetful functor pivotal \cite[\S1J]{BV}. Write $\theta_X$ for the scalar of the twist $\theta=u^{-1}j$ on a simple $X$, where $u$ is the Drinfeld isomorphism. Since $Z(\cC)$ is nondegenerate \cite[Cor.~3.9]{DGNO}, these scalars are roots of unity \cite[Thm.~2.24]{Lac}.

\begin{thm}\label{thm:gauss}
For any pivotal fusion category $\cC$, any $a,b\in\{L,R\}$ and either sign,
\[\sum_{X\in\Irr(Z(\cC))}d_X^a d_X^b\theta_X^{\pm1}=\dim(\cC).\]
\end{thm}

\begin{proof}
The slope $s_i=d_i^L/d_i^R$ on simples $i$ of $\cC$ defines a tensor automorphism $s$ of the identity \cite[\S4C]{BV}. Its values form a finite subgroup $G\subset\bC^\times$ and give a faithful grading $\cC=\bigoplus_{g\in G}\cC_g$. The neutral component $\cF=\cC_1$ is spherical.

We first show that $\dim(\cC)=|G|\dim(\cF)$. Put $R_g=\sum_{i\in\Irr(\cC_g)}d_i^L[i]$ in the complexified Grothendieck ring. For simple $V,k\in\cC_g$ the coefficient of $[k]$ in $[V]R_1$ is
\[\sum_{i\in\Irr(\cF)}d_i^L[V\otimes i:k]=\sum_{i\in\Irr(\cF)}d_i^L[V^*\otimes k:i]=d_{V^*}^L d_k^L=d_V^R d_k^L.\]
Thus $[V]R_1=d_V^R R_g$. Applying $d^R$ and cancelling $d_V^R\ne0$ gives $d^R(R_g)=\dim(\cF)$ for every $g$. Summing over $G$ proves the claim.

Since $G$ is abelian, each homogeneous component of a central object inherits its half-braiding. Thus every simple of $Z(\cC)$ has a degree. The invertible object $\1_s=(\1,s)$ of $Z(\cC)$ has both dimensions and twist equal to $1$. For a simple $X$ of degree $g$, we have $c_{\1_s,X}=\id_X$ and $c_{X,\1_s}=s_X=g\,\id_X$ under the unit identifications. Thus balancing gives $\theta_{\1_s\otimes X}=g\theta_X$. Tensoring by $\1_s$ permutes the simples of degree $g$ without changing their dimensions. Their contribution is therefore unchanged by multiplication by $g^{\pm1}$ and vanishes for $g\ne1$.

It remains to sum over the neutral component $\cB\subset Z(\cC)$. The underlying objects of $\cB$ belong to $\cF$, so the two dimensions agree on $\cB$. Write $d$ for their common value. Gelaki, Naidu and Nikshych identify $\cB$ with the equivariantization $Z(\cF)^G$ \cite[Thm.~3.5 and Cor.~3.7]{GNN}. The forgetful functor $F:\cB\to Z(\cF)$ restricts half-braidings. It is braided and pivotal, hence preserves twists and dimensions.

Let $I$ be the left adjoint of $F$. For $Y\in Z(\cF)$ we have $FI(Y)\simeq\bigoplus_{g\in G}T_g(Y)$, where $T_g$ denotes the action of $g$. For simple $V\in\cC_g$ we have $V\otimes Y\simeq T_g(Y)\otimes V$ in $\cC$ by \cite[(26)]{GNN}. Taking right dimensions gives $d(T_g(Y))=d(Y)$, so $d(I(Y))=|G|d(Y)$.

For $X\in\Irr(\cB)$ and $Y\in\Irr(Z(\cF))$ put $m_{XY}=[F(X):Y]=[I(Y):X]$. If $m_{XY}\ne0$ then $\theta_X=\theta_Y$. By adjunction and M\"uger's spherical center theorem \cite[Thm.~1.2]{Mug},
\[\sum_X d(X)^2\theta_X^{\pm1}=\sum_{X,Y}d(X)m_{XY}d(Y)\theta_Y^{\pm1}=|G|\sum_Y d(Y)^2\theta_Y^{\pm1}=|G|\dim(\cF)=\dim(\cC).\qedhere\]
\end{proof}

For a nondegenerate braided fusion category $\cD$ with pivotal structure $j$, put
\[\xi_j(\cD)=\frac{1}{\sqrt{\dim(\cD)}}\sum_{X\in\Irr(\cD)}d_X^Ld_X^R\theta_X.\]
We divide Lacabanne's Gauss sum \cite[Def.~2.12]{Lac} by the positive square root. For spherical $j$ this gives the multiplicative central charge.

\begin{cor}\label{cor:obstruction}
If $\xi_j(\cD)\ne1$ for every pivotal structure $j$ on $\cD$, then no fusion category with braided center equivalent to $\cD$ admits a pivotal structure.
\end{cor}
\begin{proof}
A pivotal structure on such a category $\cC$ would induce one on $\cD$ with $\xi_j(\cD)=1$ by Theorem~\ref{thm:gauss}, since $\dim Z(\cC)=\dim(\cC)^2$ and $\dim(\cC)>0$ \cite[Thm.~2.1]{BV}, \cite[Thm.~2.3]{ENO}.
\end{proof}

\section{A fusion category without a pivotal structure}\label{sec:example}
To apply Corollary~\ref{cor:obstruction}, we seek a Witt-trivial nondegenerate braided fusion category $\cD$ whose unique pivotal structure has multiplicative central charge $-1$.

Let $W(\mathfrak g,k)$ denote the WZW category at level $k$ with its positive spherical structure. In $\cS=W(\mathfrak{sp}_6,4)$ the unique nontrivial invertible $J$ has conformal weight $3$ \cite[\S3]{LZ}. Thus $T=\1\oplus J$ is the regular algebra of a Tannakian subcategory. Let $\cE=\cS_T^0$ be the nondegenerate category of local $T$-modules with its positive pivotal structure \cite[Cor.~3.30]{DMNO}, \cite[Thms.~1.17--1.18]{KO}. Fix $\zeta=e^{2\pi i/16}$ and $\gamma\in\Aut(\bC)$ with $\gamma(\zeta)=\zeta^3$. A superscript $\gamma$ denotes Galois conjugation, and $\cA^{\rev}$ denotes $\cA$ with braiding $c^{\rev}_{X,Y}=c_{Y,X}^{-1}$.

\begin{thm}\label{thm:counterexample}
There exists a fusion category $\cC$ with a braided equivalence
\[Z(\cC)\simeq\cD:=(\cE^\gamma)^{\boxtimes 3}\boxtimes\cE^{\rev}.\]
The unique pivotal structure on $\cD$ is spherical and has multiplicative central charge $-1$. No such $\cC$ admits a pivotal structure.
\end{thm}

\begin{proof}
We first recall Lin and Zheng's argument for uniqueness \cite[Lem.~3.1]{LZ}. The simples of $\cS$ are diagrams in a $3\times4$ rectangle. Tensoring by $J$ takes the rotated complement and tensoring by the one-box object $V$ adds or removes a box \cite[\S\S3, 4.2]{ORS}.

If $M$ is a nonunit invertible in $\cE$, its underlying object $X$ has Frobenius--Perron dimension $\FPdim(T)=2$ \cite[Thm.~1.18]{KO}. Neither $\1$ nor $J$ occurs in $X$ since both induce the unit. Hence $X$ is simple, and the action gives $J\otimes X\simeq X$. Its diagram admits both a removal and an addition. As $V$ is self-dual,
\[\dim\operatorname{Hom}(V^{\otimes2},X\otimes X^*)=\dim\End(V\otimes X)\ge2.\]
Since $V^{\otimes2}$ consists of the unit and the two diagrams of size two, some two-box simple $Y$ occurs in $X\otimes X^*$. Tensoring by $J$ preserves $X\otimes X^*$, so $\1,J,Y,J\otimes Y$ all occur. The last two have sizes two and ten and are noninvertible, contradicting $\FPdim(X\otimes X^*)=4$.

Thus neither $\cE$ nor $\cD$ has nontrivial invertibles. By \cite[Lem.~3.31(iii)]{DGNO}, $\Aut_\otimes(\id_{\cD})=1$. Hence the product spherical structure is the unique pivotal structure on $\cD$.

Write $[\cA]$ for the Witt class of $\cA$ \cite[\S5]{DMNO} and put $\cI_n=W(\so_n,1)$. Passing to local modules over a connected \'etale algebra or taking a conformal extension preserves the Witt class \cite[Prop.~5.4 and (34)]{DMNO}, \cite[\S2.6]{ORS}. Thus $[\cE]=[\cI_{21}]=[\cI_7]^3$ by the adjoint and block diagonal embeddings
\[(\mathfrak{sp}_6)_4\subseteq(\so_{21})_1\supseteq(\so_7)_1^{\oplus3}.\]
The indices are $4$ for the adjoint and $1$ for each block. All three Sugawara charges are $21/2$.

For $n=7,21$, $\cI_n$ is Ising with spin dimension $\sqrt2$ and spin twist $\zeta^n$ \cite[\S5.1]{RW}. In $\cI_{21}^\gamma$ these become $-\sqrt2$ and $\zeta^{15}$ since $\sqrt2=\zeta^2+\zeta^{-2}$. By the Ising fusion rules, changing the sign of the pivotal structure on the spin object gives the positive pivotal structure with $(\sqrt2,-\zeta^{15})=(\sqrt2,\zeta^7)$. Thus $\cI_{21}^\gamma\simeq\cI_7$ as braided categories by \cite[Cor.~B.16, Prop.~B.20 and Rem.~B.22(i)]{DGNO}. Conjugation preserves Witt relations since it commutes with centers. Hence
\[[\cE^\gamma]^3=[\cI_{21}^\gamma]^3=[\cI_7]^3=[\cE].\]
Thus $[\cD]=[\cE^\gamma]^3[\cE]^{-1}=1$. By \cite[Prop.~5.8]{DMNO}, there is a fusion category $\cC$ with a braided equivalence $Z(\cC)\simeq\cD$.

For the positive pivotal structures we have $\xi(\cE)=\xi(\cI_{21})=\zeta^5$ by \cite[Lem.~5.27]{DMNO}. The categorical dimension signature is a Witt invariant \cite[Thm.~3.5]{NRWZ}, so
\[\operatorname{sgn}\gamma(\sqrt{\dim(\cE)})=\operatorname{sgn}\gamma(\sqrt{\dim(\cI_{21})})=\operatorname{sgn}\gamma(2)=1.\]
Thus $\gamma(\sqrt{\dim(\cE)})=\sqrt{\dim(\cE^\gamma)}$. Conjugating the Gauss sum gives $\xi(\cE^\gamma)=\gamma(\zeta^5)=\zeta^{15}$. Uniqueness on $\cE^\gamma$ rules out the sign change used on $\cI_{21}^\gamma$. Reversing the braiding inverts the central charge and Deligne products multiply central charges, so
\[\xi(\cD)=(\zeta^{15})^3\zeta^{-5}=\zeta^{40}=-1.\]
Corollary~\ref{cor:obstruction} excludes a pivotal structure on every $\cC$ with this center.
\end{proof}

\begin{rmk}
By \cite[Cor.~4.1(i)]{DMNO}, the rank-$48$ fusion category $\cC_0$ of Lin and Zheng \cite[Thm.~1.1]{LZ} has braided center $Z(\cC_0)\simeq\cD_0$, where $\cD_0=\cE^\gamma\boxtimes\cE^{\rev}\boxtimes W(\mathfrak g_2,4)$. The embeddings $(\mathfrak g_2)_4\subseteq(\so_{14})_1\supseteq(\so_7)_1^{\oplus2}$ give $[W(\mathfrak g_2,4)]=[\cI_7]^2$ and charge $\zeta^{14}$ for the positive pivotal structure \cite[(33), (34) and Appendix]{DMNO}. Thus $[\cD_0]=1$ and its unique pivotal structure \cite[Lem.~3.1]{LZ} has charge $\zeta^{15-5+14}=-1$. Hence Corollary~\ref{cor:obstruction} applies to $\cC_0$.

For both examples the spherical case of Theorem~\ref{thm:gauss} already suffices. Indeed, if $Z(\cC)$ has no nontrivial invertibles, then $(\1,s)\simeq\1$ for the slope $s$ of any pivotal structure on $\cC$. Hence $s=\id$ and the pivotal structure is spherical.
\end{rmk}

\section{Pivotal fusion categories without spherical structures}\label{sec:cover}
The sphericalization of a fusion category $\cF$ has a distinguished invertible object $\e$ of dimension $-1$. We adjoin a square root of $\e$. Any spherical structure on the enlarged category must give $\e$ dimension $1$. We show that such a change of sign would single out a fusion subcategory equivalent to $\cF$.

\begin{thm}\label{thm:cover}
For every fusion category $\cF$ there is a pivotal fusion category $\cP(\cF)$ of rank $4\rk(\cF)$. It admits a spherical structure if and only if $\cF$ does.
\end{thm}
\begin{proof}
In Shimizu's pivotal cover $\cF^{\mathrm{piv}}$, an object is a pair $(X,\phi)$ with $\phi:X\xrightarrow{\sim}X^{**}$. A morphism $f:(X,\phi)\to(Y,\psi)$ is a map $f:X\to Y$ in $\cF$ satisfying $f^{**}\phi=\psi f$. Up to the canonical identifications, the tensor product is $(X\otimes Y,\phi\otimes\psi)$ and the canonical pivotal structure is $j_{(X,\phi)}=\phi$ \cite[Def.~4.1 and Thm.~4.2]{Shi}.

Let $\delta:\id_{\cF}\to(-)^{****}$ be the canonical Radford isomorphism. The pairs with $\phi^{**}\phi=\delta_X$ form the sphericalization $\widetilde{\cF}$ of $\cF$, on which $j$ is spherical \cite[Rem.~3.1 and Prop.~5.14]{ENO}. Each simple $X$ of $\cF$ has two simple lifts $(X,\pm\phi_X)$ in $\widetilde{\cF}$, exchanged by tensoring with the sign object $\e=(\1,-1)$ of dimension $-1$ \cite[\S5.1]{O}.

Put $t=(\1,\ii)$ in $\cF^{\mathrm{piv}}$, where $\ii^2=-1$. Then $t^2\simeq\e$, and tensoring with $t$ on either side sends $(X,\phi)$ to $(X,\ii\phi)$. Let
\[\cP(\cF)=\widetilde{\cF}\oplus(t\otimes\widetilde{\cF})\]
be the full additive subcategory generated by the two summands. It is closed under tensor products and duals since $t^2\in\widetilde{\cF}$ and $t^*\simeq t\otimes\e$. Its objects are direct sums of the lifts $(X,\ii^a\phi_X)$ for $X\in\Irr(\cF)$ and $a\in\bZ/4$. By Schur's lemma and the morphism condition, each lift has scalar endomorphisms and there are no nonzero maps between distinct lifts. Thus $\cP(\cF)$ is a fusion category of rank $4\rk(\cF)$ and inherits the pivotal structure $j$.

Suppose $p$ is a spherical structure on $\cP(\cF)$. Since $t$ is invertible,
\[d_p(t)=d_p(t^*)=d_p(t)^{-1},\;\text{so}\; d_p(\e)=d_p(t)^2=1.\]
On $\widetilde{\cF}$, the two spherical structures $j$ and $p$ differ by a tensor automorphism $\lambda=j^{-1}\circ p$ of the identity functor. Write $\lambda_Y$ for its scalar on a simple object $Y$. Changing the pivotal structure multiplies the left and right dimensions by reciprocal scalars, so
\[\lambda_Y d_j(Y)=d_p(Y)=\lambda_Y^{-1}d_j(Y).\]
Since $d_j(Y)\ne0$, we have $\lambda_Y=\pm1$. In particular, $\lambda_\e=-1$ because $d_j(\e)=-1$ and $d_p(\e)=1$.

The objects on which $\lambda$ acts trivially form a fusion subcategory $\widetilde{\cF}_+$ by naturality and monoidality. Since $\lambda_{\e\otimes Y}=-\lambda_Y$, exactly one lift of each simple of $\cF$ belongs to $\widetilde{\cF}_+$. The forgetful functor $\widetilde{\cF}_+\to\cF$ thus induces a bijection on simple objects and is fully faithful by Schur's lemma and semisimplicity. Transporting $j|_{\widetilde{\cF}_+}$ along this tensor equivalence gives a spherical structure on $\cF$.

Conversely, let $s$ be a spherical structure on $\cF$. For each $(X,\phi)$ in $\cP(\cF)$, naturality and compatibility with duals give $\phi^{**}s_X=s_{X^{**}}\phi=s_X^{**}\phi$. Thus $s_X$ is a morphism from $(X,\phi)$ to $(X,\phi)^{**}=(X^{**},\phi^{**})$. These maps form a pivotal structure by naturality and monoidality of $s$. The forgetful functor to $\cF$ is then pivotal, so the left and right traces agree.
\end{proof}

\begin{cor}\label{cor:no-spherical-structure}
There exists a pivotal fusion category that admits no spherical structure.
\end{cor}
\begin{proof}
By Theorem~\ref{thm:counterexample} there is a fusion category $\cC$ with braided center $(\cE^\gamma)^{\boxtimes 3}\boxtimes\cE^{\rev}$, and $\cC$ admits no pivotal structure. In particular, $\cC$ admits no spherical structure. Theorem~\ref{thm:cover} therefore gives a pivotal fusion category $\cP(\cC)$ with no spherical structure.
\end{proof}

\newpage
\noindent\textbf{AI statement:} GPT-6.3 Astra was used in the preparation of the manuscript. The authors take full responsibility for the content of this paper.

\begingroup
\small
\raggedright
\let\oldbib\thebibliography
\renewcommand{\thebibliography}[1]{\oldbib{#1}\setlength{\itemsep}{2pt}\setlength{\parsep}{0pt}}
\bibliographystyle{abbrv}
\bibliography{MyRef}
\endgroup

\bigskip
\begingroup
\small
\raggedright
\noindent\textsc{Hanlin Lin}\\
Qiuzhen College, Tsinghua University, Beijing 100084, China\\
\emailaddress{linhl24@mails.tsinghua.edu.cn}

\medskip
\noindent\textsc{Yilong Wang}\\
Beijing Institute of Mathematical Sciences and Applications, Beijing 101408, China\\
\emailaddress{wyl@bimsa.cn}

\medskip
\noindent\textsc{Hao Zheng}\\
Institute for Applied Mathematics, Tsinghua University, Beijing 100084, China\\
Beijing Institute of Mathematical Sciences and Applications, Beijing 101408, China\\
\emailaddress{haozheng@mail.tsinghua.edu.cn}
\endgroup
\end{document}